\documentclass{article}

\usepackage{arxiv}

\usepackage[utf8]{inputenc}
\usepackage[T1]{fontenc}
\usepackage{amsmath,amssymb,amsthm}
\usepackage{hyperref}

\theoremstyle{plain}
\newtheorem{theorem}{Theorem}
\newtheorem{lemma}{Lemma}

\newtheorem{corollary}{Corollary}

\theoremstyle{definition}

\newtheorem{remark}{Remark}

\usepackage{graphicx}

\title{On a Representation for the Half-Sum of Products}

\author{
 Kirill V.~Kapitonets \\
 BAUMAN MSTU, GRADUATE 1990\\
 MCC EuroChem\\
 Moscow\\
 Russian Federation\\
 \texttt{kkapitonets@live.com} \\
}

\begin{document}

\maketitle

\begin{abstract}
We establish a closed-form determinantal representation for the expression $\tfrac{1}{2}\bigl(\prod_{j=1}^k (T_j + V_j) + \prod_{j=1}^k (T_j - V_j)\bigr)$ over an arbitrary commutative ring as the determinant of a skew-stepped $k \times k$ matrix $A_k(T, V)$. Motivated by representing trigonometric harmonics of sums of phases arising from prime factorizations in Dirichlet series, this identity yields immediate determinantal formulas for the cosine of a sum of arbitrary angles $\cos(\varphi_1 + \dots + \varphi_k)$ (showing that $\det M_k$ is identically real for all $k \ge 1$), the hyperbolic cosine of a sum $\cosh(x_1 + \dots + x_k)$, and the generating sum of elementary symmetric polynomials of even degrees. Applying the subset expansion of $\det M^{(n)}(t)$ to truncated Titchmarsh sums $S_{\mathrm{dir}}(t) = \sum_{n=1}^N n^{-1/2}\cos(\theta(t) - t\log n)$, we obtain a combinatorial decomposition into $2^{\pi(N)}$ prime-supported components and illustrate their behavior numerically. The main algebraic theorem and its trigonometric and hyperbolic corollaries have been formally verified in \textbf{Lean~4} (\textbf{Mathlib}).
\end{abstract}

\keywords{determinant, semiseparable matrices, goniometric determinants, cosine of a sum of angles, elementary symmetric polynomials, Titchmarsh sums, formal verification, Lean~4}

\section{Introduction}
\label{sec:intro}

The problem of expressing trigonometric functions of a sum of several angles in a compact matrix form arises naturally in the study of Dirichlet series and the Riemann zeta function: in oscillating harmonics of the form $\cos(\theta(t) - t\log n)$, the prime factorization $n = \prod_{j=1}^r p_j^{\alpha_j}$ turns $\log n$ into the linear combination $\sum_{j=1}^r \alpha_j \log p_j$, reducing the harmonic to the cosine of a sum of elementary phases. Classical approaches typically rely either on products of $2 \times 2$ orthogonal rotation matrices or on tridiagonal continuant matrices generating Chebyshev polynomials $T_k(\cos\varphi) = \cos(k\varphi)$ for multiple angles~\cite{Krattenthaler1999, Prasolov1994}.

If one seeks instead to represent the cosine of a sum of \emph{arbitrary} angles $\varphi_1, \dots, \varphi_k$ as the determinant of a single matrix $M_k \in \mathbb{C}^{k \times k}$, a matrix with a remarkably simple row structure emerges: its diagonal entries are $\cos\varphi_i$, while the entries above and below the diagonal are $i\sin\varphi_i$ and $-i\sin\varphi_i$, respectively. This construction belongs to the classical tradition of goniometric determinants~\cite{Muir1923}, yet unlike tangent-based determinantal identities for $\cos(\varphi_1 + \dots + \varphi_k)$, it avoids any division by $\cos\varphi_i$ and holds unconditionally for all real angles. Moreover, despite the presence of the imaginary unit and the non-Hermitian nature of $M_k$ when the angles $\varphi_i$ differ, its determinant turns out to be purely real for all $k \ge 1$ and equals $\cos(\varphi_1 + \dots + \varphi_k)$.

An inspection of the proof reveals that no trigonometric specificity is required: the identity holds over any commutative ring $R$ in which $2$ is invertible, providing a determinantal realization of the half-sum of two products $\tfrac{1}{2}\bigl(\prod_{j=1}^k (T_j + V_j) + \prod_{j=1}^k (T_j - V_j)\bigr)$ within the class of rank-$1$ semiseparable matrices~\cite{Vandebril2008}. From this general algebraic identity, the original formula for the cosine of a sum of angles, as well as its hyperbolic and combinatorial counterparts, follow immediately.

\section{Main Algebraic Theorem}
\label{sec:main_theorem}

Let $R$ be a commutative associative ring with identity in which $2 = 1 + 1$ is invertible (for instance, $R = \mathbb{R}$, $\mathbb{C}$, or the polynomial ring $\mathbb{Q}[T_1,\dots,T_k,V_1,\dots,V_k]$). For an integer $k \ge 1$ and tuples $T = (T_1, \dots, T_k) \in R^k$, $V = (V_1, \dots, V_k) \in R^k$, we define the matrix $A_k(T, V) \in R^{k \times k}$ by
\begin{equation}
  A_k(T, V) =
  \begin{pmatrix}
    T_1 & V_1 & V_1 & \cdots & V_1 \\
    -V_2 & T_2 & V_2 & \cdots & V_2 \\
    -V_3 & -V_3 & T_3 & \cdots & V_3 \\
    \vdots & \vdots & \vdots & \ddots & \vdots \\
    -V_k & -V_k & -V_k & \cdots & T_k
  \end{pmatrix},
  \qquad
  \bigl(A_k(T, V)\bigr)_{ij} =
  \begin{cases}
    T_i, & i = j, \\
    V_i, & j > i, \\
    -V_i, & j < i.
  \end{cases}
  \label{eq:Ak_def}
\end{equation}

We also introduce the auxiliary matrix $C_k(T, V) \in R^{k \times k}$ obtained from $A_k(T, V)$ by replacing its last ($k$-th) row with the all-ones vector $(1, 1, \dots, 1)$:
\begin{equation}
  \bigl(C_k(T, V)\bigr)_{ij} =
  \begin{cases}
    1, & i = k, \\
    \bigl(A_k(T, V)\bigr)_{ij}, & i < k.
  \end{cases}
  \label{eq:Ck_def}
\end{equation}

\begin{lemma}[Recurrence relations for $C_k$ and $A_k$]
\label{lem:recurrence}
For every integer $n \ge 1$, the following identities hold:
\begin{align}
  \det C_{n+1}(T, V) &= (T_n - V_n)\,\det C_n(T, V), \label{eq:rec_C} \\
  \det A_{n+1}(T, V) &= (T_{n+1} + V_{n+1})\,\det A_n(T, V) - V_{n+1}(T_n - V_n)\,\det C_n(T, V), \label{eq:rec_A}
\end{align}
where the matrices $A_n(T, V)$ and $C_n(T, V)$ on the right-hand sides are formed from the first $n$ entries $(T_1, \dots, T_n)$ and $(V_1, \dots, V_n)$.
\end{lemma}

\begin{proof}
Subtract the $n$-th column of $C_{n+1}(T, V)$ from its $(n+1)$-st column; this leaves the determinant unchanged. Since the last two entries in every row $i < n$ are equal to $V_i$, the last column of the transformed matrix $\widetilde{C}_{n+1}$ contains a single nonzero entry, located at position $(n, n+1)$ and equal to $V_n - T_n$ (as the last row yields $1 - 1 = 0$). Expanding $\det \widetilde{C}_{n+1}$ along the last column gives
\[
  \det C_{n+1}(T, V) = (-1)^{n + (n+1)} (V_n - T_n)\,\det C_n(T, V) = (T_n - V_n)\,\det C_n(T, V),
\]
which proves~\eqref{eq:rec_C}.

Similarly, subtract the $n$-th column of $A_{n+1}(T, V)$ from its $(n+1)$-st column. In the last column of the resulting matrix $\widetilde{A}_{n+1}$, precisely two entries remain nonzero:
\begin{itemize}
  \item at position $(n+1, n+1)$, the entry is $T_{n+1} - (-V_{n+1}) = T_{n+1} + V_{n+1}$, whose cofactor minor equals $\det A_n(T, V)$;
  \item at position $(n, n+1)$, the entry is $V_n - T_n$, whose cofactor minor is obtained from $C_n(T, V)$ by multiplying its last row by $-V_{n+1}$ and thus equals $-V_{n+1}\det C_n(T, V)$.
\end{itemize}
Expanding $\det \widetilde{A}_{n+1}$ along the last column yields
\[
  \det A_{n+1}(T, V) = (T_{n+1} + V_{n+1})\,\det A_n(T, V) + (-1)^{n+(n+1)}(V_n - T_n)(-V_{n+1})\,\det C_n(T, V),
\]
which simplifies to~\eqref{eq:rec_A}. \qedhere
\end{proof}

\begin{theorem}[Closed-form formula for $\det A_k(T, V)$]
\label{thm:main_det}
For every $k \ge 1$ and any tuples $T, V \in R^k$, we have
\begin{equation}
  \det A_k(T, V) = \frac{1}{2}\left( \prod_{j=1}^{k} (T_j + V_j) + \prod_{j=1}^{k} (T_j - V_j) \right).
  \label{eq:main_formula}
\end{equation}
Moreover, for every $n \ge 1$,
\begin{equation}
  \det C_{n+1}(T, V) = \prod_{j=1}^{n} (T_j - V_j).
  \label{eq:C_formula}
\end{equation}
\end{theorem}

\begin{proof}
For $n = 1$, $C_1(T, V) = (1)$ has determinant $1$, while $C_2(T, V) = \begin{pmatrix} T_1 & V_1 \\ 1 & 1 \end{pmatrix}$ has determinant $T_1 - V_1$. Repeated application of the recurrence~\eqref{eq:rec_C} by induction yields~\eqref{eq:C_formula} for all $n \ge 1$.

We prove~\eqref{eq:main_formula} by induction on $k \ge 1$. For $k = 1$, both sides of~\eqref{eq:main_formula} equal $T_1$. Assume that~\eqref{eq:main_formula} holds for $k = n \ge 1$. Substituting~\eqref{eq:main_formula} and~\eqref{eq:C_formula} into the recurrence~\eqref{eq:rec_A}, we obtain
\begin{align*}
  \det A_{n+1}(T, V)
  &= (T_{n+1} + V_{n+1}) \cdot \frac{1}{2}\left( \prod_{j=1}^{n} (T_j + V_j) + \prod_{j=1}^{n} (T_j - V_j) \right)
     - V_{n+1} \prod_{j=1}^{n} (T_j - V_j) \\
  &= \frac{1}{2} \prod_{j=1}^{n+1} (T_j + V_j)
     + \frac{1}{2}(T_{n+1} + V_{n+1} - 2V_{n+1}) \prod_{j=1}^{n} (T_j - V_j) \\
  &= \frac{1}{2}\left( \prod_{j=1}^{n+1} (T_j + V_j) + \prod_{j=1}^{n+1} (T_j - V_j) \right),
\end{align*}
which completes the induction. \qedhere
\end{proof}

\begin{remark}[Companion formula for the half-difference of products]
\label{rem:odd_part}
Combining~\eqref{eq:main_formula} and~\eqref{eq:C_formula} immediately gives a determinantal representation for the half-difference of products:
\[
  \frac{1}{2}\left( \prod_{j=1}^{k} (T_j + V_j) - \prod_{j=1}^{k} (T_j - V_j) \right)
  = \det A_k(T, V) - \det C_{k+1}(T, V).
\]
\end{remark}

\section{Trigonometric, Hyperbolic, and Combinatorial Corollaries}
\label{sec:corollaries}

\begin{corollary}[Determinantal representation of the cosine of a sum of angles]
\label{cor:cos_sum}
Let $k \ge 1$, $\varphi_1, \dots, \varphi_k \in \mathbb{R}$, and let $M_k \in \mathbb{C}^{k \times k}$ be given by $M_k = A_k(T, V)$ with $T_j = \cos\varphi_j$ and $V_j = i\sin\varphi_j$. Then
\begin{equation}
  \det M_k = \cos(\varphi_1 + \cdots + \varphi_k),
  \label{eq:det_cos}
\end{equation}
and, in particular, $\operatorname{Re}\det M_k = \cos(\varphi_1 + \cdots + \varphi_k)$ and $\operatorname{Im}\det M_k = 0$ for all $k \ge 1$.
\end{corollary}

\begin{proof}
By Euler's formula, $T_j \pm V_j = \cos\varphi_j \pm i\sin\varphi_j = e^{\pm i\varphi_j}$. Applying Theorem~\ref{thm:main_det}, we get
\[
  \det M_k = \frac{1}{2}\left( \prod_{j=1}^{k} e^{i\varphi_j} + \prod_{j=1}^{k} e^{-i\varphi_j} \right)
  = \frac{e^{i(\varphi_1 + \cdots + \varphi_k)} + e^{-i(\varphi_1 + \cdots + \varphi_k)}}{2}
  = \cos(\varphi_1 + \cdots + \varphi_k). \qedhere
\]
\end{proof}

\begin{remark}[Combinatorial interpretation of the vanishing imaginary part]
\label{rem:combinatorics}
When $\det M_k$ is expanded over the symmetric group $S_k$, terms with an odd number of off-diagonal entries carry purely imaginary weights, yet cancel pairwise via mutually inverse cycles of odd length (which share the same permutation parity and opposite numbers of ascents and descents), whereas the signed sum over even-length derangements yields the coefficient $+1$ for $(-1)^{|S|/2}\prod_{j \in S}\sin\varphi_j \prod_{j \notin S}\cos\varphi_j$.
\end{remark}

\begin{corollary}[Hyperbolic cosine of a sum]
\label{cor:cosh_sum}
For any real numbers $x_1, \dots, x_k \in \mathbb{R}$, the determinant of the real matrix $H_k = A_k(T, V) \in \mathbb{R}^{k \times k}$ with $T_j = \cosh x_j$ and $V_j = \sinh x_j$ equals
\[
  \det H_k = \cosh(x_1 + \cdots + x_k).
\]
\end{corollary}

\begin{proof}
Substituting $T_j \pm V_j = \cosh x_j \pm \sinh x_j = e^{\pm x_j}$ into Theorem~\ref{thm:main_det}, we obtain $\det H_k = \tfrac{1}{2}\bigl(e^{x_1+\cdots+x_k} + e^{-(x_1+\cdots+x_k)}\bigr) = \cosh(x_1 + \cdots + x_k)$. \qedhere
\end{proof}

\begin{corollary}[Elementary symmetric polynomials of even degrees]
\label{cor:sym_poly}
In the polynomial ring $\mathbb{Q}[x_1, \dots, x_k]$, setting $T_j = 1$ and $V_j = x_j$ gives
\[
  \det A_k(1, x) = \sum_{m=0}^{\lfloor k/2 \rfloor} e_{2m}(x_1, \dots, x_k),
\]
where $e_0 = 1$ and $e_{2m}(x_1, \dots, x_k) = \sum_{1 \le j_1 < \dots < j_{2m} \le k} x_{j_1}\cdots x_{j_{2m}}$ is the elementary symmetric polynomial of degree $2m$.
\end{corollary}

\begin{proof}
By Vieta's formulas, $\prod_{j=1}^k (1 \pm x_j) = \sum_{r=0}^{k} (\pm 1)^r e_r(x_1, \dots, x_k)$. Taking the half-sum in~\eqref{eq:main_formula} cancels all odd-degree terms and doubles the even-degree terms $r = 2m$, which are then divided by~$2$. \qedhere
\end{proof}

\section{Combinatorial Decomposition of Titchmarsh Sums via Determinant Subsets}
\label{sec:numerical}

Returning to the motivating setting from Section~\ref{sec:intro}, consider the truncated Dirichlet sum in Titchmarsh's formula at $\sigma = \tfrac{1}{2}$:
\begin{equation}
  S_{\mathrm{dir}}(t) = \sum_{n=1}^{N} n^{-1/2}\cos(\theta(t) - t\log n),
  \label{eq:S_dir}
\end{equation}
where $\theta(t)$ is the Riemann--Siegel theta function. Let $p_1, \dots, p_K$ ($K = \pi(N)$) be all primes not exceeding $N$. For each $n \in \{1, \dots, N\}$ with prime factorization $n = \prod_{i=1}^{K} p_i^{a_i(n)}$, Corollary~\ref{cor:cos_sum} expresses $\cos(\theta(t) - t\log n)$ as $\det M^{(n)}(t)$ with phase tuple $\varphi^{(n)}(t) = \bigl(\varphi_0(t), \varphi_1^{(n)}(t), \dots, \varphi_K^{(n)}(t)\bigr) = \bigl(\theta(t), -a_1(n)t\log p_1, \dots, -a_K(n)t\log p_K\bigr)$.

Expanding $\det M^{(n)}(t)$ over even-cardinality index subsets $S \subseteq \{0, 1, \dots, K\}$ ($|S|$ even) as in Remark~\ref{rem:combinatorics} and interchanging the summation over $n$ and $S$, we decompose~\eqref{eq:S_dir} into $2^K$ subset components:
\begin{equation}
  S_{\mathrm{dir}}(t) = \sum_{\substack{S \subseteq \{0, 1, \dots, K\}\\ |S|\text{ even}}} F_S(t),
  \qquad
  F_S(t) = \sum_{n=1}^{N} d_{S,n}(t),
  \label{eq:S_decomp}
\end{equation}
where each elementary term is given by
\[
  d_{S,n}(t) = n^{-1/2}(-1)^{|S|/2}
    \left(\prod_{i \in S} \sin\varphi_i^{(n)}(t)\right)
    \left(\prod_{i \notin S} \cos\varphi_i^{(n)}(t)\right).
\]
Notice a structural sparsity property of~\eqref{eq:S_decomp}: whenever $i \in S \setminus \{0\}$ and $p_i \nmid n$, we have $a_i(n) = 0$ and hence $\sin\varphi_i^{(n)}(t) = 0$, so $d_{S,n}(t) \equiv 0$. Consequently, the sum defining $F_S(t)$ is supported exclusively on integers $n \le N$ divisible by $\prod_{i \in S \setminus \{0\}} p_i$.

\begin{figure}[htbp]
  \centering
  \includegraphics[width=0.95\textwidth]{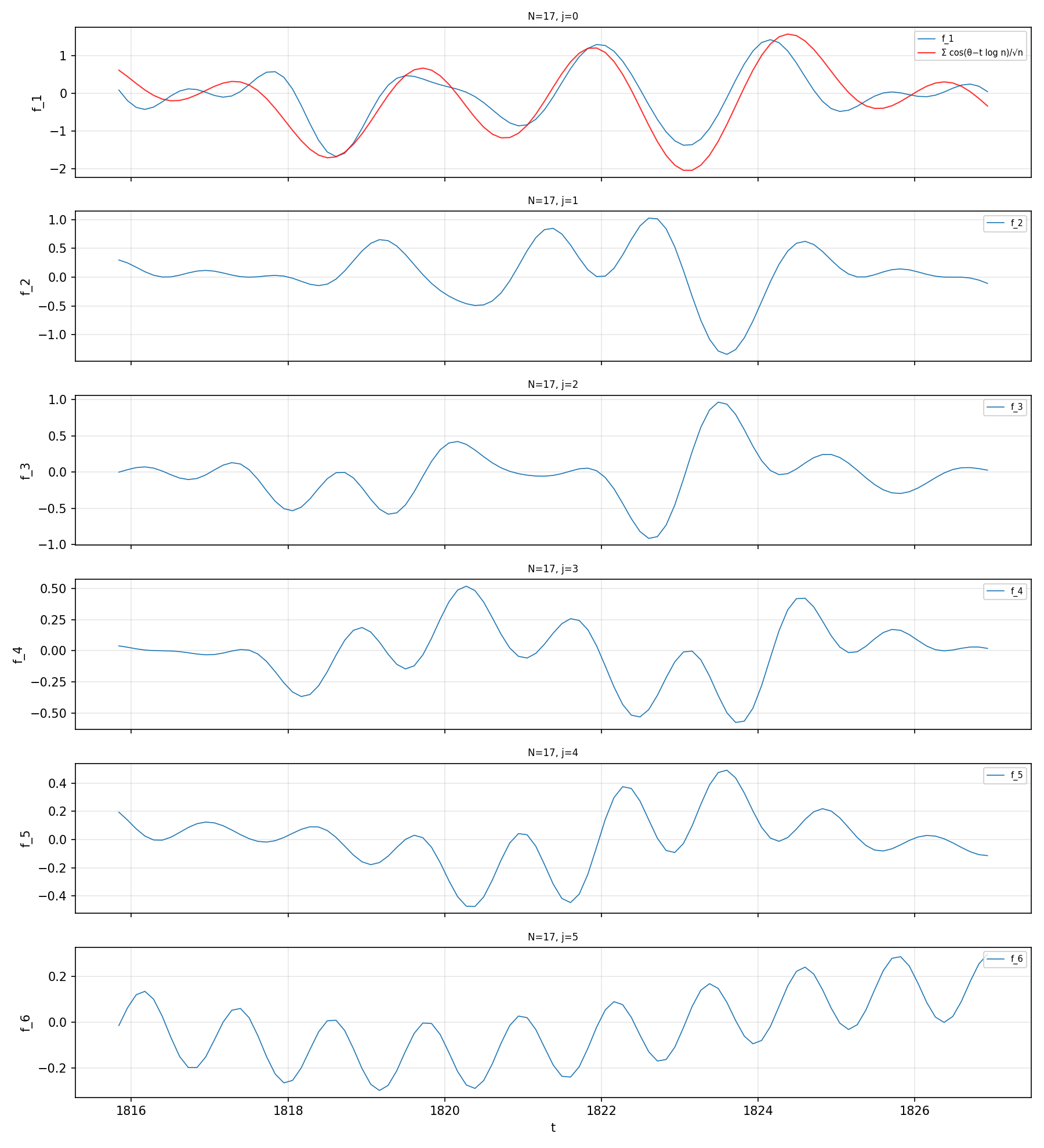}
  \caption{Leading subset components $f_1 = F_\emptyset(t)$ (compared against $S_{\mathrm{dir}}(t)$) and pairwise sine components $f_2, \dots, f_6$ for $N = 17$ ($K = \pi(17) = 7$) on $t \in [2\pi N^2, 2\pi N^2 + 10\pi/\log N]$.}
  \label{fig:subset_components}
\end{figure}

\begin{figure}[htbp]
  \centering
  \includegraphics[width=0.95\textwidth]{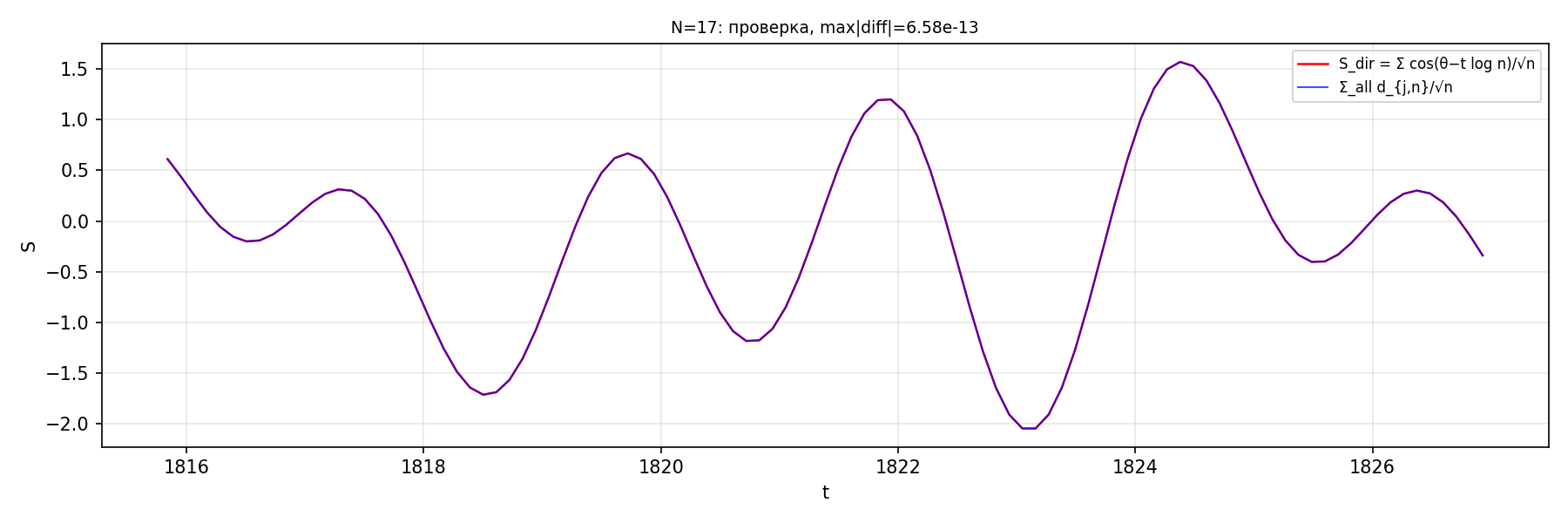}
  \caption{Numerical verification of the subset expansion~\eqref{eq:S_decomp} for $N = 17$: comparison of the direct sum $S_{\mathrm{dir}}(t)$ and the sum over all $2^{\pi(17)} = 128$ even subsets $S_{\mathrm{all}}(t)$ (machine-precision agreement $\sim 10^{-15}$).}
  \label{fig:subset_check}
\end{figure}

Figures~\ref{fig:subset_components} and~\ref{fig:subset_check} illustrate this decomposition for $N = 17$ ($K = \pi(17) = 7$, $128$ even subsets) over $10$ characteristic periods of length $H = \pi/\log N$ starting at $T_0 = 2\pi N^2$. Figure~\ref{fig:subset_components} displays the leading pure-cosine component $f_1 = F_\emptyset(t)$ alongside the full sum $S_{\mathrm{dir}}(t)$ and the first five two-element subset components $f_2, \dots, f_6$, while Figure~\ref{fig:subset_check} confirms exact reconstruction $\max_t |S_{\mathrm{all}}(t) - S_{\mathrm{dir}}(t)| < 10^{-14}$. The Python script generating these figures is included in Appendix~\ref{app:code}.

\section{Formal Verification in Lean 4}
\label{sec:lean}

The main algebraic theorem (Theorem~\ref{thm:main_det}) over an arbitrary commutative ring (formalized as $2\det A_k(T, V) = \prod_{j=1}^k (T_j + V_j) + \prod_{j=1}^k (T_j - V_j)$, theorem \texttt{two\_mul\_det\_matA}), together with the trigonometric and hyperbolic corollaries (Corollaries~\ref{cor:cos_sum} and~\ref{cor:cosh_sum}, including the vanishing imaginary part $\operatorname{Im}\det M_k = 0$), has been formally verified in the interactive theorem prover \textbf{Lean~4} using the mathematical library \textbf{Mathlib}~\cite{Moura2021, Mathlib2020} (file \texttt{MatrixCosGeneral.lean}). The formalization contains no unproven placeholders (\texttt{sorry}) and relies solely on the standard axioms of classical mathematics (\texttt{propext}, \texttt{Classical.choice}, \texttt{Quot.sound}).

\appendix
\section{Python Script for Subset Decomposition}
\label{app:code}

The following self-contained Python script computes the subset components $F_S(t)$ in~\eqref{eq:S_decomp} for $N \in \{15, 16, 17, 18, 19\}$ and produces Figures~\ref{fig:subset_components}--\ref{fig:subset_check}.

\begin{verbatim}
import numpy as np
import matplotlib
matplotlib.use("Agg")
import matplotlib.pyplot as plt
from itertools import combinations

def is_prime(n):
    if n < 2: return False
    if n < 4: return True
    if n % 2 == 0 or n % 3 == 0: return False
    i = 5
    while i * i <= n:
        if n % i == 0 or n % (i + 2) == 0: return False
        i += 6
    return True

def primes_upto(n):
    return [p for p in range(2, n + 1) if is_prime(p)]

def primepi(n):
    return len(primes_upto(n))

def theta(t):
    t = np.asarray(t, dtype=float)
    return (t / 2 * np.log(t / (2 * np.pi)) - t / 2 - np.pi / 8
            + 1 / (48 * t) + 7 / (5760 * t**3) + 31 / (80640 * t**5))

def subsets_even(M):
    out = []
    for j in range(0, M + 1, 2):
        for S in combinations(range(M), j):
            out.append(S)
    return out

def factorization(n, primes):
    a = []
    m = n
    for p in primes:
        cnt = 0
        while m % p == 0:
            m //= p
            cnt += 1
        a.append(cnt)
    return a

def d_term(t, S, primes, a, th, weight):
    """Determinant term of order K+1 with weight n^{-1/2}."""
    angles = [th] + [-t * a[i] * np.log(primes[i]) for i in range(len(primes))]
    val = np.ones_like(t, dtype=float)
    for i in range(len(angles)):
        val = val * (np.sin(angles[i]) if i in S else np.cos(angles[i]))
    return weight * ((-1) ** (len(S) // 2)) * val

N_LIST = [15, 16, 17, 18, 19]
K_PERIODS = 10
K_STEPS = 10
J_LIST = [0, 1, 2, 3, 4, 5]

for N in N_LIST:
    K = primepi(N)
    primes = primes_upto(N)
    if K == 0:
        continue

    H = np.pi / np.log(N)
    DT = H * K_PERIODS
    h = H / K_STEPS
    T0 = 2 * np.pi * N**2
    T1 = T0 + DT
    t = np.arange(T0, T1 + 1e-12, h)
    th = theta(t)

    S_list = subsets_even(K + 1)
    max_j = max(J_LIST)
    if max_j >= len(S_list):
        continue

    f = {j: np.zeros_like(t) for j in J_LIST}
    S_dir = np.zeros_like(t)
    S_all = np.zeros_like(t)

    for n in range(1, N + 1):
        a = factorization(n, primes)
        w = 1.0 / np.sqrt(n)
        for j in J_LIST:
            f[j] = f[j] + d_term(t, S_list[j], primes, a, th, w)
        S_dir = S_dir + w * np.cos(th - t * np.log(n))
        for S in S_list:
            S_all = S_all + d_term(t, S, primes, a, th, w)

    err = np.max(np.abs(S_all - S_dir))
    print(f"N={N}: max|S_all - S_dir| = {err:.3e}")

    fig, axes = plt.subplots(len(J_LIST), 1,
                             figsize=(12, 2.2 * len(J_LIST)), sharex=True)
    for k, j in enumerate(J_LIST):
        axes[k].plot(t, f[j], lw=0.8, label=f"f_{k+1}")
        if k == 0:
            axes[k].plot(t, S_dir, lw=1.0, color='red', alpha=0.8,
                         label=r"$\sum \cos(\theta - t\log n)/\sqrt{n}$")
        axes[k].set_ylabel(f"f_{k+1}")
        axes[k].set_title(f"N={N}, j={j}", fontsize=8)
        axes[k].grid(True, alpha=0.3)
        axes[k].legend(fontsize=7, loc='upper right')
    axes[-1].set_xlabel("t")
    fig.tight_layout()
    out = f"functions_N{N}_theta_det.png"
    fig.savefig(out, dpi=150)
    plt.close(fig)

    fig2, ax2 = plt.subplots(figsize=(12, 4))
    ax2.plot(t, S_dir, lw=1.2, color='red',
             label=r"$S_{\mathrm{dir}} = \sum \cos(\theta - t\log n)/\sqrt{n}$")
    ax2.plot(t, S_all, lw=1.0, color='blue', alpha=0.7,
             label=r"$\sum_{\mathrm{all}} d_{j,n}/\sqrt{n}$")
    ax2.set_xlabel("t")
    ax2.set_ylabel("S")
    ax2.set_title(f"N={N}: verification, max|diff|={err:.2e}", fontsize=9)
    ax2.grid(True, alpha=0.3)
    ax2.legend(fontsize=8)
    fig2.tight_layout()
    fig2.savefig(f"check_N{N}.png", dpi=150)
    plt.close(fig2)
    print(f"N={N}: {out}, check_N{N}.png")
\end{verbatim}

\end{document}